\documentclass[12pt,leqno]{amsart}
\newcommand{\version}{December 07, 2026}
\usepackage{amssymb}
\usepackage{esint}
\usepackage{mathtools}
\usepackage{hyperref}
\usepackage{cleveref}
\usepackage[dvipsnames]{xcolor}
\makeatletter
\newcommand*{\rom}[1]{\expandafter\@slowromancap\romannumeral #1@}
\makeatother
\title{Haj{\l}asz Sobolev extension domains revisited}
\author{Sylvester Eriksson-Bique}
\address[S.~Eriksson-Bique]{Department of Mathematics and Statistics, University
of Jyv\"askyl\"a, P.O. Box 35, FI-40014, University of Jyv\"askyl\"a, Finland} \email{sylvester.d.eriksson-bique@jyu.fi}
\author{Riddhi Mishra}
\address[R.~Mishra]{Department of Mathematics and Statistics, University
of Jyv\"askyl\"a, P.O. Box 35, FI-40014, University of Jyv\"askyl\"a, Finland} \email{riddhi.r.mishra@jyu.fi}
 \author{Janne Taipalus}
\address[J.~Taipalus]{Department of Mathematics and Statistics, University
of Jyv\"askyl\"a, P.O. Box 35, FI-40014, University of Jyv\"askyl\"a, Finland} \email{janne.m.m.taipalus@jyu.fi}

plus 6pt minus 12pt
\newtheorem{theorem}{Theorem}
\newtheorem{lemma}[theorem]{Lemma}
 \newtheorem{proposition}
[theorem]{Proposition}

\theoremstyle{definition}
\newtheorem{remark}[theorem]{Remark}
\newtheorem{definition}[theorem]{Definition}

\newcommand{\barint}{
\rule[.036in]{.12in}{.009in}\kern-.16in \displaystyle\int }
\newcommand{\barcal}{\mbox{$ \rule[.036in]{.11in}{.007in}\kern-.128in\int
$}}
\newcommand{\diam}{\mathop{\mathrm {diam}}}

\newcommand{\Eu}{\scalebox{0.6}{$Eu$}}
\newcommand{\E}{\scalebox{0.7}{$E_{1}u$}}
\def\diam{\operatorname{diam}}
\def\supp{{\rm supp\,}} \def\dist{{\rm dist\,}}

 \renewcommand{\epsilon}{\varepsilon}

\newcommand{\Om}{\Omega}

 \renewcommand{\phi}{\varphi} \newcommand
{\R}{\mathbb{R}}

 \DeclareMathOperator{\tr}
\subjclass[2020]{46E35}
\keywords{Sobolev function, Sobolev extension domain}
\date{\version}
\thanks{The first named author has been partially supported by the Research
Council of Finland  grant 354241. The second named author has been supported by Finnish Centre of
Excellence in Randomness and Structures (FiRST), Research Council of Finland project no. 364210. The third named author has been supported
by the Research Council of Finland grant 354241 and the Emil Aaltonen Foundation through the research group ``Quasiworld network''. This work was partially supported by the Simons Foundation grant (award no. SFI-MPS-T-Institutes-00010825) and from State Treasury funds as part of a task commissioned by the Minister of Science and Higher Education under the project “Organization of the Simons Semesters at the Banach Center - New Energies in 2026-2028” (agreement no. MNiSW/2025/DAP/491)."}
\begin{document}
\begin{abstract}
We study extension operators for Haj{\l}asz-Sobolev spaces $M^{1,p}$ on a doubling metric measure space for the full range $0<p<\infty$. We prove that every $M^{1,p}$-extension domain admits a bounded Sobolev extension operator satisfying $L^q$ estimates for every $0<q\leq \infty$. For unbounded domains, we characterize when these estimates can be combined with control of the homogeneous $M^{1,p}$ seminorm.
\end{abstract}

\maketitle
%%%%%%%%%%%%%%%%%%%%%%%%%%%%%% %%%%%%%%%%%%%%%%%%%%%%%%%%%%%%
\section{Introduction} 
Let $\Omega\subset \mathbb{R}^n$ be a domain (namely, a nonempty, open, and connected set) and let
$1< p<\infty$. 
Recall that $\Omega$ is called a $W^{1,p}$-extension domain if every function in the classical Sobolev space $W^{1,p}(\Omega)$ admits an extension belonging to $W^{1,p}(\mathbb{R}^n)$ with norm controlled by the original Sobolev norm. The theory of Sobolev extension domains has been studied extensively and has revealed a close relationship between the existence of extension operators and the geometry of the underlying domain. For example, Haj{\l}asz, Koskela, and Tuominen in \cite{HKT} proved that  every $W^{1,p}$-extension domain
satisfies the following measure density condition:
\begin{equation}\label{eq:ahlfors}
|B(x, r)\cap\Omega|\geq C r^n,%|B(x, r)|,
\end{equation}
for every $x\in\overline\Omega$ and  $0<r\leq1$. This measure density condition expresses a quantitative lower bound on the proportion of the domain in small balls centered on its closure.  

Calder\'on \cite{calderon} (for $1<p<\infty$) and Stein \cite{stein} (for $p=1$ and $p=\infty$) have shown that Lipschitz domains are $W^{1,p}$-extension domains for $1\leq p\leq \infty$. Later, Jones \cite{Jones:acta} proved that the more general $(\epsilon, \delta)$-domains are also $W^{1,p}$-extension domains. For more details regarding examples of extension domains, see \cite{Mazya2, KP, SKV, Heronkoskela}.

Frank, Koskela, and Mishra \cite{FKM} recently revisited the $W^{1,p}-$extension problem and introduced a refined perspective based on the distinction between full Sobolev norm control and gradient norm control. More precisely, they studied extension operators satisfying estimates in which the Lebesgue-norm of the function and the Lebesgue-norm of the gradient are treated separately, leading to the notions of Lebesgue extension operators and Lebesgue-Dirichlet extension operators. Motivated by this distinction between full-norm boundedness and separate control of the function and its gradient, we investigate the corresponding extension problem for Haj{\l}asz-Sobolev space on a more general setting of metric measure spaces.  

Let $(X,d,\mu)$ be a metric space equipped with a metric $d$ and a nonnegative Borel regular measure $\mu$ which is positive and finite on balls. A domain is a nonempty, open and connected subset of $X$. For $0<p<\infty$, the space $M^{1,p}(\Om)$ consists of the functions $u\in L^p(\Omega)$ admitting a nonnegative $g\in L^{p}(\Om)$ such that 
\begin{equation}
    |u(x)-u(y)| \leq d(x,y)(g(x)+g(y))
\end{equation}
outside a fixed set of measure zero. Such a function $g$ is called a Haj{\l}asz gradient of $u$. Introduced by Haj{\l}asz in \cite{Hajlasz96}, these Sobolev spaces are known to coincide with the classical Sobolev spaces $W^{1,p}$ on $\mathbb{R}^n$ when $1<p<\infty$. Their definition, however, is given by means of a pointwise inequality and therefore remains meaningful in settings where differentiable structures are unavailable. As a result, Haj{\l}asz--Sobolev spaces have played a fundamental role in analysis on metric spaces, particularly in nonlinear potential theory and geometric analysis.  

For a measurable set $A \subset X$, let $\mathcal{D}_{A}(u)$ be the collection of Haj{\l}asz gradients of $u$ on $A$ and we write
\begin{equation*}
    [u]_{\dot{M}^{1,p}(A)}:= \inf_{g_u\in \mathcal{D}_A(u) \cap L^p(A)} \|g_u\|_{L^{p}(A)}.
\end{equation*}
Thus $\|u\|_{M^{1,p}(A)} = \|u\|_{L^p(A)}+ [u]_{\dot{M}^{1,p}(A)}$. For $0<p<1$ these quantities are understood as a quasi-norm and a quasi-seminorm, respectively. We say that $\Omega\subset X$ is an $M^{1,p}$-extension domain with $0<p<\infty$, if $\Omega$ is a domain, with the property that every function in $M^{1,p}(\Om)$ has an extension that belongs to $M^{1,p}(X)$, with norm controlled by the original norm. More precisely, an $M^{1,p}$-extension domain admits a map $E: M^{1,p}(\Om)\to M^{1,p}(X)$ such that $Eu|_{\Om}\equiv u$ and there exists $C>0$ such that 
\begin{equation}\label{exop}
    \|Eu\|_{M^{1,p}(X)} \leq C \|u\|_{M^{1,p}(\Om)}
\end{equation}
holds for all $u\in M^{1,p}(\Omega)$. We call $E$ that satisfies \eqref{exop} a bounded $M^{1,p}$-extension operator and do not require to be linear.

 Measure bounds and extension problems for Haj{\l}asz--Sobolev spaces are already well understood. For $1 \leq p <\infty$, Haj{\l}asz, Koskela, and Tuominen \cite[Theorem~5]{HKTR} characterized $M^{1,p}$-extension domains in $Q$-Ahlfors regular geodesic metric measure spaces by a measure density condition.  Later, Alvarado, Yang, and Yuan \cite[Corollary~1.3]{AYY22} established a corresponding characterization in doubling metric measure spaces for $0<p<\infty$, under a local uniform perfectness assumption satisfied by nontrivial connected domains. In particular, an $M^{1,p}$-extension domain satisfies 
 \begin{equation}\label{Rmdc}
     \mu(\Om\cap B(x,r))\geq C \mu(B(x,r))
 \end{equation}
 for every $x\in \overline{\Om}$ and $0<r\leq 1$.

Our first main result shows that every $M^{1,p}$-extension domain admits an extension operator with independent control of the Lebesgue norm. Following the terminology of \cite{FKM}, we call a bounded $M^{1,p}$-extension operator $E$ a Lebesgue $M^{1,p}$-extension operator if it also acts on $L^q$ for $0<q\leq \infty$, that is,
\begin{equation}\label{lebesgue}
    \|Eu\|_{L^q(X)} \leq C_q \|u\|_{L^q(\Om)}
\end{equation}
whenever $u\in L^q(\Om)$. Furthermore, if $E$ also satisfies 
\begin{equation}\label{lebesgueDirichlet}
    [Eu]_{\dot{M}^{1,p}(X)}\leq C[u]_{\dot{M}^{1,p}(\Om)}
\end{equation}
then we call $E$ a Lebesgue-Dirichlet $M^{1,p}$-extension operator. For a precise definition, see Section \ref{preli}. This formulation makes the gradient bound independent of the choice of a particular Haj{\l}asz gradient.

\begin{theorem}\label{thm1}
 Let $X$ be a $Q$-doubling metric measure space and $0<p<\infty$. Then every $M^{1,p}$-extension domain $\Omega\subset X$ admits a %linear
Lebesgue $M^{1,p}$-extension operator.

 However, if $\mu(X)=\infty$, no bounded domain $\Om\subset X$ admits a Lebesgue--Dirichlet $M^{1,p}$-extension operator.

An unbounded domain $\Omega \subset X$ admits a Lebesgue--Dirichlet $ M^{1,p}$-extension operator if and only if there is an extension operator
\begin{equation}\label{1.4}
 E: M^{1,p}(\Omega)\to \dot{M}^{1,p}(X)
 \end{equation}
 such that there is a constant $C$ with
 \begin{equation}\label{1.5}
 [Eu]_{\dot{M}^{1,p}(X)}\leq C [u]_{\dot{M}^{1,p}(\Omega)}
 \qquad\text{for all}\ u\in M^{1,p}(\Omega) \,.
 \end{equation}
\end{theorem}

The first assertion shows that full-norm extendibility suffices to obtain all the Lebesgue estimates \eqref{lebesgue}, including the range $0<q<1$. The third assertion concerns the stronger requirement of gradient control. It says that an extension satisfying \eqref{1.5}, without a global $L^p$ bound on its values, can be replaced by one satisfying both \eqref{lebesgue} and \eqref{lebesgueDirichlet}.

The obstruction in the second assertion follows from constant functions. A bounded domain has finite measure, so $u\equiv 1$ belongs to $M^{1,p}(\Omega)$ and has zero homogeneous seminorm. The estimate \eqref{lebesgueDirichlet} forces its extension to be the constant $1$ almost everywhere on $X$, which is incompatible with $L^{p}(X)$ when $\mu(X)=\infty$. For bounded domains we therefore consider extension into a fixed containing ball, whose measure is finite.

\begin{theorem}\label{thm2}
Let $X$ be a $Q$-doubling metric measure space and $0< p<\infty$. Let $\Omega$ be a bounded
$M^{1,p}$-extension domain and fix a ball $B$ with $\Omega \subset B$.
Then there is an %linear
operator  \begin{equation}
 E: M^{1,p}(\Omega)\to M^{1,p}(B)
 \end{equation}
 so that
\begin{equation}
[Eu]_{\dot{M}^{1,p}(B)}\leq C[u]_{\dot{M}^{1,p}(\Omega)},
\end{equation}
\begin{equation}
 Eu|_{\Omega}= u
\end{equation}
and also for all $0<q\leq \infty$,
\begin{equation}
 \|Eu\|_{L^q(B)}\leq C_q \| u\|_{L^q(\Omega)}, \hspace{2mm} \text
{when}\hspace{2mm} u\in L^{q}(\Omega).
\end{equation}
\end{theorem}

A crucial step in the proof of Theorem \ref{thm1} is to strengthen the measure density condition \eqref{Rmdc} from small radii to every scale. This can be achieved by considering the gradient bound \eqref{1.5} for the extension rather than full-norm bound \eqref{exop}. We show in Lemma \ref{lem: lower measure bound} that an unbounded domain admitting an extension with the gradient bound \eqref{1.5} satisfies
 \begin{equation}\label{Rmdcc}
     \mu(\Om\cap B(x,r))\geq C \mu(B(x,r))
 \end{equation}
 for every $x\in \overline{\Om}$ and $r>0$.

 The proof combines Sobolev-Poincar\'e inequality with a selection of balls on which a cutoff function has quantitatively separated values. The resulting density estimate permits a Whitney extension construction at all scales. 

We use medians of the original function on reflected Whitney balls to define the extensions. Medians remain available throughout the range $p > 0$, where local integrability of $u$ is not automatic. Pointwise estimates for Haj{\l}asz gradients and boundedness of the maximal operator then yield the required Sobolev and Lebesgue bounds. For each $q > 0$, the auxiliary exponent in the maximal estimate can be chosen smaller than $q$; this changes the estimate but leaves
the extension operator unchanged. These arguments require neither a geodesic structure nor a Poincar\'e inequality for upper gradients on the ambient space.

The paper is organized as follows. Section \ref{preli} recalls the necessary definitions, Whitney
decompositions, and Sobolev–Poincaré inequalities. Section \ref{Aux lemma}  establishes the measure density estimate at all scales. Section \ref{Lebext} proves Theorem \ref{thm1}, and Section \ref{dicleb} proves Theorem \ref{thm2}.

\subsection{{Notational Conventions}}
We write $\mathbb{N}:=\{1,2,\dots\}$ and $\mathbb{N}_0:=\mathbb{N}\cup\{0\}$. Balls are open: $B(x,r)=\{y:\, d(x,y)<r\}$, and
$\lambda B = B(x, \lambda r)$ when $B = B(x, r)$. The symbols $A$, $\partial A$, and $\chi_A$ denote the closure, boundary, and characteristic function of $A$, respectively. The letter $C$ denotes a positive constant whose value may change from line to line; relevant dependencies are indicated when needed. We write
$a\lesssim b$ if $a \leq Cb$, and $a \sim b$ if both $a \lesssim b$ and $b \lesssim a$. Equalities and restrictions of measurable
functions are understood almost everywhere. All $L^q$ spaces on subsets of $X$ are taken with respect to the restricted measure $\mu$.

\section{Preliminaries}\label{preli}
A triplet $(X,d,\mu)$ is called a \textit{metric measure space} if $(X,d)$ is a metric space and $\mu$ is a nonnegative Borel regular measure on $X$ with the property that the measure of every metric ball is strictly positive and finite. If $\mu$ is \textit{doubling}, that is, there exists a constant $D\geq1$ such that
$$
\mu(B(x,2r))\leq D\mu(B(x,r)),
$$
for every $x\in X$ and $0<r<\infty$, then $(X,d,\mu)$ is called a \textit{doubling metric measure space.}
Given $Q>0$, we say that $\mu$ is  \textit{$Q$-doubling} if there exists a constant $C\geq 1$ such that
$$
\mu(B(y,R))
\leq
C\bigg(\frac{R}{r}\bigg)^Q \mu(B(x,r)),
$$
whenever $x,y\in X$, $0<r\leq R$, and  $B(x,r)\subset B(y,R)$.
Every doubling measure is $Q$-doubling for every $Q\geq\log_2(D)$.

Let $\mathcal D_{\Omega}(u)$ denote the collection of Haj{\l}asz gradients of $u$ on $\Omega$. That is, $g_u \in \mathcal D_{\Omega}(u)$
provided $g_u \colon \Omega \to [0,\infty]$ is measurable and there exists a set
$E \subset \Omega$ with $\mu(E)=0$ such that
\[
    |u(x)-u(y)|
    \le d(x,y)\bigl(g_u(x)+g_u(y)\bigr)
\]
for all $x,y \in \Omega \setminus E$. 
If $\Omega=X$ then we will simply write $\mathcal D(u)$ in place of $\mathcal D_{X}(u)$. For $p>0$, the Haj\l{}asz--Sobolev space $M^{1,p}(\Om)$ consists of all $u\in L^{p}(\Om)$ such that $\mathcal{D}_{\Om}(u)\cap L^{p}(\Om) \neq \emptyset$. For $u\in M^{1,p}(\Om)$, we define
\begin{equation}\label{m1pnorm}
    \|u\|_{M^{1,p}(\Om)}:= \|u\|_{L^{p}(\Om)}+ \inf_{g_u\in \mathcal D_\Omega(u)} \|g_u\|_{L^{p}(\Om)}.
\end{equation}
When $0<p<1$, the quantity in \eqref{m1pnorm} is only a quasi-norm; for simplicity, we use the term norm throughout.
As is customary, throughout this paper, equalities between measurable functions are understood to hold almost
everywhere.
\begin{definition}
Let $(X,d,\mu)$ be a metric measure space and let $0<p<\infty$. A domain (a nonempty open and connected set) $\Om\subset X$ is said to be an \textit{$M^{1,p}$-extension domain} if there exists a map 
    \begin{equation*}
        E: M^{1,p}(\Om) \to M^{1,p}(X),
    \end{equation*}
    and a constant $C>0$ such that, for every $u\in M^{1,p}(\Om)$, $Eu|_{\Om} =u$ and 
    \begin{equation*}
        \|Eu\|_{M^{1,p}(X)}\leq C \|u\|_{M^{1,p}(\Om)}.
    \end{equation*}
    The operator $E$ is called a bounded $M^{1,p}$-extension operator.
\end{definition}
\begin{definition}
    Let \(\Omega \subset X\) be an \textit{$M^{1,p}$-extension domain} and let $E$ be a bounded $M^{1,p}$- extension operator. We say that $E$ is a \textit{Lebesgue \(M^{1,p}(\Omega)\)-extension operator} if for every \(q \in (0,\infty]\) there exists a constant \(C_q\) such that for every \(u \in L^q(\Omega)\) the inequality \begin{equation}
        \lVert Eu\rVert_{L^q(X)} \leq C_q \lVert u\rVert_{L^q(\Omega)}
    \end{equation} is satisfied. Furthermore a \textit{Lebesgue \(M^{1,p}(\Omega)\)-extension operator} is a \textit{Lebesgue-Dirichlet \(M^{1,p}(\Omega)\)-extension operator} if there exists a constant \(C\) such that for every \(u \in M^{1,p}(\Omega)\) the inequality 
    \begin{equation}
        [Eu]_{\dot{M}^{1,p}(X)} \leq C [u]_{\dot{M}^{1,p}(\Om)}
     \end{equation} 
    is satisfied.
\end{definition}
\begin{definition}
    Let $(X,d,\mu)$ be a metric measure space and $u\in L^{1}_{loc}(X)$. The maximal operator $\mathcal{M}u: X \to [0,\infty]$ is defined by 
    \begin{equation}
        \mathcal{M}u(x) := \sup_{r>0}\frac{1}{\mu(B(x,r))}\int_{B(x,r)}|u(y)|d\mu(y)
    \end{equation}
\end{definition}    
\subsection{Whitney decomposition}
Our proof of Theorem \ref{thm1} will rely on the Whitney decomposition. We
begin with a reminder of this decomposition; see, e.g., \cite{HKTR}.

Let \(U \subsetneq X\) be an open set. Let \(x \in U\), define \(r(x) = \frac{\dist(x,X \setminus U)}{10}\). From the collection of balls \(\{B(x,r(x))\}_{x \in U}\) we choose a countable subfamily \(\{B(x_i,r(x_i))\}_{i \in I}\) such that it is a maximal subfamily with the property that the balls \(\{B(x_i,\frac{r(x_i)}{5})\}\) are pairwise disjoint. We denote this family by \(\mathcal B\). We introduce some shorthand notations: \( B(x_i,r_i) = B(x_i,r(x_i))\).
\begin{lemma}\label{Lemma 1}
 Let \(\mathcal B = \{B(x_i,r_i)\}_{i \in I}\) be a Whitney covering of \(U\). Now the following hold: 
 \begin{enumerate}
 \item the balls \(B(x_i,\frac{r_i}{5})\) are pairwise disjoint,
 \item $\bigcup_{i}B(x_i,r_i)= U$,
 \item \(B(x_i,5r_i)\subset U\),
 \item if $x\in B(x_i,5r_i)$, then $5r_i< \dist(x,X
\setminus U)< 15r_i$,
 \item For each \(x_i\) there exists \(x_i^{\star}\in X
\setminus U\)
 such that \(d(x_i^{\star}, x_i)<15r_i\),
 \item There exists \(M \in \mathbb{N}\) such that \(\sum_{i\in I}\chi_{B(x_i,5r_i)}(x)\leq M\) for all \(x\in U\). \end{enumerate}
\end{lemma}
For such a Whitney covering of $U$, we can associate a
Lipschitz partition of unity.
\begin{lemma}\label{Lemma 2}
 Given a Whitney covering $\{B(x_i,r_i)\}_{i \in I}$ of $U$, there
exists a partition of unity $\{\phi_{i}\}_{i\in I}$ so that 
\begin{enumerate}
 \item $\supp\phi_{i}\subset B(x_i,2r_i)$,
 \item $0\leq \phi_{i}(x)\leq 1$ for all $x\in X$,
 \item there exists a constant $K$ such that each $\phi_{i}$ is $K
r_i^{-1}$-Lipschitz,
 \item $\sum_{i\in I}\phi_{i}(x)= \chi_{U}(x)$ for all $x
\in X$.
 \end{enumerate}
\end{lemma}
We recall two important estimates from  \cite[Theorem~20  and Remark~21]{agh20}. 
\medskip

\noindent\textit{Local Sobolev inequality:} Let $(X,d,\mu)$ be a $Q$-doubling 
metric measure space and $0< q<Q$.  There exists a positive constant $C$ such that
\begin{equation}\label{GBLS}
\|u\|_{L^{q^*}(B)}\leq 
        \frac{C}{\mu(2B)^{\frac{1}{Q}}}\left[\diam{(B)}\,\|g_u\|_{L^{q}(2B)}+\|u\|_{L^{q}(2B)}\right]
\end{equation}	
holds for every ball $B\subset X$, $u\in {M}^{1,q}(2B)$, and  $g_u\in \mathcal D_{2B}(u)$, where $q^*=Qq/(Q-q)$. 
\bigskip

% \textit{Local Sobolev inequality:} Let $X$ be a $Q$-doubling and $Q$-lower Ahlfors regular metric measure space and $0< p<Q$. Then there exists a positive constant $C$ such that
% %
% \begin{equation}\label{GBLS}
% \left(\int_{X} |u|^{p^*} \, d\mu\right)^{1/p^*}\leq 
%         C\inf_{g\in \mathcal D(u)}\left(
%     \int_{X} g^p \, d\mu
%     \right)^{1/p}+\frac{C}{{\rm diam}(X)}\left(\int_{X} |u|^p \, d\mu\right)^{1/p}
% \end{equation}	
% holds for each $u\in {M}^{1,p}(X)$, where $p^*=Qp/(Q-p)$. 

\noindent\textit{Sobolev-Poincar\'e inequality:} Let $(X,d,\mu)$ be a $Q$-doubling 
metric measure space and $0< q<Q$.  There exists a positive constant $C$ such that
\begin{equation}\label{local Sobolev Poincare}
\inf_{\gamma\in\mathbb{R}}\|u-\gamma\|_{L^{q^*}(B)}\leq 
        C\frac{\diam{(B)}}{\mu(2B)^{\frac{1}{Q}}}\,\|g_u\|_{L^{q}(2B)}
\end{equation}	
holds for every ball $B\subset X$, $u\in {M}^{1,q}(2B)$, and  $g_u\in \mathcal D_{2B}(u)$, where $q^*=Qq/(Q-q)$.

\noindent\textit{p-Poincar\'e inequality:}
Let \((X, d, \mu)\) be a metric measure space with diameter \(\diam(X) < \infty\) and finite positive total measure \(0 < \mu(X) < \infty\), and let \(p \in (0, \infty)\). Suppose that $u\in M^{1,p}(X)$ and $g_u\in \mathcal{D}(u)$. Then there exists a positive constant $C$ such that
\begin{equation}\label{global p Poincare}
\inf_{\gamma\in\mathbb{R}}\|u-\gamma\|_{L^{p}(X)}\leq 
        C{\diam{(X)}}\,\|g_u\|_{L^{p}(X)}
\end{equation}	
holds where $C$ is a positive constant depending only on $p$.

%The assumption that $\Omega$ is nonempty and open in Lemma~\ref{iteration} is only used to ensure that $(\Omega,d,\mu)$ is a metric measure space.

%Recall that, given $q,Q\in(0,\infty)$, we set $q^*_Q:=\frac{qQ}{Q-q}$ if $q<Q$ and $q^*_Q:=\infty$, otherwise. Here and thereafter, we define $\frac{1}{\infty}:=0$. 

The following result appeared \cite[Corollary~1.3]{AYY22},.
\begin{proposition}\label{HKT}
 Let $X$ be a $Q$-doubling metric measure space and $p\in (0,\infty)$. Let $\Omega \subset X$ be an $M^
{1,p}$-extension domain. Then there exists $\delta>0$ such that for all $x
\in \overline{\Omega}$ and $0 < r \leq 1$ one has $$
 \mu(\Omega \cap B(x,r))\geq \delta \, \mu(B(x,r)) \,.
 $$
\end{proposition}
\section{Auxiliary Lemma}\label{Aux lemma}

\begin{lemma}\label{lem: lower measure bound}
Let $(X,d,\mu)$ be a metric measure space, where $\mu$ is a $Q$-doubling measure for some $Q\in(0,\infty)$ and let $p\in (0,\infty)$. If $\Omega\subset X$ is an unbounded domain such that there is an extension operator
 $$ E: M^{1,p}(\Omega) \to \dot{M}^{1,p}(X)$$
 with
 \begin{equation}
 \label{edef} [Eu]_{\dot{M}^{1,p}(X)}\leq C[u]_{\dot{M}^{1,p}(\Om)}
 \qquad\text{for all}\ u\in M^{1,p}(\Omega) \,.
 \end{equation}
 Then there exists $\delta>0$ such that for all $x\in\overline\Omega$
and $r>0$ one has
 \begin{equation}\label{MDC}
 \mu(\Omega \cap B(x,r))\geq \delta \, \mu(B(x,r)) \,.
 \end{equation}
\end{lemma}
\begin{proof}
We first establish \eqref{MDC} for the points $x\in \Omega$. To this end, fix $x\in \Omega$, $r>0$ and $c = \frac{D^{-3}}{2}$. Define $B:= B(x,r)$. %Proof of the Lemma is broken into 3 parts. In part 1 we show that under certain assumptions we get a contradiction with Sobolev extendability on \(\Omega\). In parts 2 and 3 we show that whenever the negation of \eqref{MDC} holds for some ball then there also exists a ball satisfying the assumptions of part 1. Thus leading to the fact that if there exists even one ball satisfying the negation of \eqref{MDC}, then \(\Omega\) cannot be an extension domain. 
 Suppose that \(B\) satisfies
  \begin{equation}\label{doublingcond}
	\mu(\tfrac{1}{2}B \cap \Omega) > c\mu(B \cap \Omega)
\end{equation} and 
\begin{equation}\label{neg:conc:meas}
	\mu(\Omega \cap 8B\setminus B) \geq c\mu(B \cap \Omega).
\end{equation}
Define a function \(u \in M^{1,p}(\Omega)\) by setting 
\[u(y) = \begin{cases} 1, &y \in \tfrac{1}{2}B \cap \Omega\\
2 - \frac{2d\left(x,y\right)}{r}, &y \in (B \setminus \tfrac{1}{2}B)\cap\Omega\\
0, &\text{otherwise}.
\end{cases}\] 
It is straightforward to check that $u$ is $\frac{2}{r}$-Lipschitz fuction on $\Omega$ supported on $B\cap\Omega$ and that \(g_u :=\frac{2}{r}\chi_{B \cap \Omega}\) is a Haj{\l}asz gradient of $u$.
Let \(s > \max\{p,Q\}\) and \(p^*=\frac{sp}{s-p}\). Since there exists $E$ that satisfies \eqref{edef} and one can check that \(Eu \in M^{1,p}(\tilde B)\) for any ball \(\tilde B\), we can apply \cite[Theorem 20]{agh20} and take then take the infimum over all the Haj{\l}asz upper gradients of \(Eu\) to get that
\begin{equation}\label{Alv:SoboPoincare}
\begin{split}
\inf_{\gamma\in \R}(\barint_{8B} | Eu-\gamma|^{p^*}\,d\mu)^{\frac{1}{p^*}} &\leq \frac{{C}8r}{\mu(16B)^\frac{1}{p}}[Eu]_{\dot{M}^{1,p}(X)}\\
&\leq \frac{C8r}{\mu(16B)^\frac{1}{p}}\big(\int_{\Omega \cap B} \big(\frac{2}{r}\big)^p\,d\mu\big)^{\frac{1}{p}} \\
&= \frac{16C\mu(\Omega \cap B)^\frac{1}{p}}{\mu(16B)^\frac{1}{p}}.
\end{split}
\end{equation}
Hence
\begin{equation}\label{eq18}
    \begin{split}
        \inf_{\gamma\in \R}(\barint_{8B} | Eu-\gamma|^{p^*}\,d\mu)^{\frac{1}{p^*}} &\leq C \big(\frac{\mu(\Omega \cap B)}{\mu(B)}\big)^{\frac{1}{p}}.
    \end{split}
\end{equation}
Let \(\gamma > \frac{1}{2}\). Then 
\begin{equation}\label{18}
\begin{split}
        \big(\barint_{8B} \lvert Eu-\gamma\rvert^{p^*}\,d\mu\big)^{\frac{1}{p^*}}  &\geq \frac{1}{\mu(8B)^{\frac{1}{p^*}}} \big(\int_{\Omega \cap 8B \setminus B} \lvert u-\gamma\rvert^{p^*}\,d\mu + \int_{\tfrac{1}{2}B \cap \Omega} \lvert Eu-\gamma\rvert^{p^*} \,d\mu \big)^{\frac{1}{p^*}}\\
&\geq  \frac{1}{\mu(8B)^{\frac{1}{p^*}}} \big(\int_{\Omega \cap 8B \setminus B} \lvert\gamma\rvert^{p^*}\,d\mu + \int_{\tfrac{1}{2}B \cap \Omega}  \lvert1-\gamma\rvert^{p^*} \,d\mu \big)^{\frac{1}{p^*}}\\
&\geq \frac{1}{\mu(8B)^{\frac{1}{p^*}}} \big(\int_{\Omega \cap 8B \setminus B} (\frac{1}{2})^{{p^*}}\,d\mu \big)^{\frac{1}{p^*}}\\
&= \frac{\mu(\Omega \cap 8B \setminus B)^{\frac{1}{p^*}}}{2\mu(8B)^{\frac{1}{p^*}}}.
    \end{split}
\end{equation}
Since $\mu$ is doubling and satisfies \eqref{neg:conc:meas}, from \eqref{18} we get that
\begin{equation}\label{eq20}
    \big(\barint_{8B} |Eu-\gamma|^{p^*}\,d\mu\big)^{\frac{1}{p^*}} \geq \frac{1}{2}\big(\frac{c}{D^3}\big)^{\frac{1}{p^*}} \big(\frac{\mu(\Omega \cap B)}{\mu(B)}\big)^{\frac{1}{p^*}}.
\end{equation}
Next, let \(\gamma \leq \frac{1}{2}\). Then 
\begin{equation}\label{20}
    \begin{split}
        \big(\barint_{8B} |Eu-\gamma|^{p^*}\,d\mu\big)^{\frac{1}{p^*}}  &\geq \frac{1}{\mu(8B)^{\frac{1}{p^*}}} \big(\int_{\Omega \cap 8B \setminus B} | u-\gamma|^{p^*}\,d\mu + \int_{(\tfrac{1}{2}B)\cap \Omega} | Eu-\gamma|^{p^*} \,d\mu \big)^{\frac{1}{p^*}}\\
&\geq \frac{1}{\mu(8B)^{\frac{1}{p^*}}} \big(\int_{\Omega \cap 8B \setminus B} \lvert\gamma\rvert^{p^*}\,d\mu + \int_{(\tfrac{1}{2}B)\cap \Omega} (1-\gamma)^{p^*} \,d\mu \big)^{\frac{1}{p^*}}\\
&\geq \frac{1}{\mu(8B)^{\frac{1}{p^*}}} \big(\int_{(\tfrac{1}{2}B)\cap \Omega} (\frac{1}{2})^{p^*} \,d\mu \big)^{\frac{1}{p^*}}\\
&= \frac{\mu(\Omega \cap \tfrac{1}{2}B)^{\frac{1}{p^*}}}{2\mu(8B)^{\frac{1}{p^*}}}.
    \end{split}
\end{equation}
Since $\mu$ is doubling and satisfies \eqref{doublingcond}, from \eqref{20} we get that
\begin{equation}\label{eq22}
     \big(\barint_{8B} |Eu-\gamma|^{p^*}\,d\mu\big)^{\frac{1}{p^*}} > \frac{1}{2}\big(\frac{c}{D^3}\big)^{\frac{1}{p^*}}\big(\frac{\mu(\Omega \cap B)}{\mu(B)}\big)^\frac{1}{p^*}.
\end{equation}
Hence from \eqref{eq18}, \eqref{eq20} and \eqref{eq22} we get that
\begin{equation}
    \big(\frac{\mu(\Omega \cap B)}{\mu(B)}\big)^{\frac{1}{p^*}} \leq C \big(\frac{\mu(\Omega \cap B)}{\mu(B)}\big)^{\frac{1}{p}},
\end{equation}
from which we obtain that any ball \(B\) satisfying \eqref{doublingcond} and \eqref{neg:conc:meas} also satisfies \begin{equation}\label{den:low:bound}
	0 < \delta < \frac{\mu(\Omega \cap B)}{\mu(B)}
\end{equation} where we have chosen \(\delta = \frac{C^{\frac{pp^*}{p-p^*}}}{2}\), this choice does not depend on the ball \(B\).

Next we prove that \eqref{MDC} holds by contradiction.

Assume that \eqref{MDC} does not hold. Then for any \(\tilde\delta > 0\) there exists some ball \(B\) such that the inequality \begin{equation}\label{meas:den:neg}
	\frac{\mu(B \cap \Omega)}{\mu(B)} < \tilde\delta
\end{equation} holds. Since \(\tilde\delta\) can be arbitrarily small we can assume \(\tilde\delta < \delta\) where \(\delta\) is the one appearing in \eqref{den:low:bound}.
From above we have that \eqref{doublingcond} and \eqref{neg:conc:meas} cannot both hold since our choice of \(\tilde\delta\) would then immediately contradict the existence of the extension operator \(E\).

Case 1: Assume that \eqref{doublingcond} doesn't hold.
Let \(B_k = 2^{-k}B\), where
we choose \(k\) to be the smallest index such that for \(B_k\) the condition \eqref{doublingcond} holds. Such a \(k\) exists because \(\Omega\) is open and \(\mu\) is doubling.

Since \eqref{doublingcond} does not hold for any of the smaller indices, we get that
\begin{equation}\label{k-1}
	\mu(B_k \cap \Omega) \leq c\mu(B_{k-1} \cap \Omega)
\end{equation}
and \begin{equation}\label{iterated}
	\mu(B_k \cap \Omega) \leq c^{k}\mu(B \cap \Omega)
\end{equation}
hold.

Also, since \eqref{meas:den:neg} holds, we get that
 \begin{equation*}
	\frac{\mu(B_{k} \cap \Omega)}{\mu(B_{k})} \leq \frac{(Dc)^{k}\mu(B \cap \Omega)}{\mu(B)} \leq \frac{\mu(B \cap \Omega)}{\mu(B)} < \tilde\delta.
\end{equation*}
Also, from \eqref{k-1} we have
\begin{equation}
    \begin{split}
    	\mu((8B_k\setminus B_k) \cap \Omega) &\geq \mu((2B_k\setminus B_k) \cap \Omega)\\
         &= \mu(B_{k-1} \cap \Omega) - \mu(B_k \cap \Omega)\\ &\geq \mu(B_{k-1} \cap \Omega) - c\mu(B_{k-1} \cap \Omega)\\ &\geq (1-c) \mu(B_{k-1} \cap \Omega)\\ &\geq c \mu(B_{k} \cap \Omega).
    \end{split}
\end{equation}
Hence \(B_k\) satisfies \eqref{doublingcond}, \eqref{neg:conc:meas} and \eqref{meas:den:neg}. Contradicting the existence of $E$ satisfying \eqref{edef} since that would lead to \eqref{den:low:bound}.

Case 2: Assume that \eqref{doublingcond} holds. That is \eqref{meas:den:neg} and \eqref{doublingcond} hold. If \eqref{neg:conc:meas} also holds, then from the first part, we will arrive at the contradiction to the existence of $E$ that satisfying \eqref{edef}. 

Suppose that \eqref{neg:conc:meas} does not hold, which means
\begin{equation}\label{neg:2B}
    \begin{split}
        \mu((8B \setminus B) \cap \Omega) < c\mu(B \cap \Omega).
    \end{split}
\end{equation}
By virtue of \(\Omega\) being connected and unbounded there exists a point \(y \in \Omega\) such that \(B' = B(y,\tfrac{1}{2}r) \subset 2B \setminus B\).
 Also, since $\mu$ is doubling, from \eqref{meas:den:neg} and \eqref{neg:2B}, we have
 \begin{equation}
     \begin{split}
        \mu(B' \cap \Omega) &\leq \mu((2B \setminus B) \cap \Omega) \\
        &\leq c\mu(B \cap \Omega)\\
        &< c\tilde\delta\mu(2B)\\ &\leq c\tilde\delta D^3\mu(B') < \tilde\delta \mu(B'). 
     \end{split}
 \end{equation}

Since $B\cap \Omega \subset (8B' \setminus B')\cap \Omega $, by monotonicity of $\mu$, \eqref{neg:2B} and the choice of $c$, we get that
\begin{equation}\label{A=8}
    \begin{split}
        \mu((8B' \setminus B') \cap \Omega) &\geq \mu(B \cap \Omega)\\
        &> (1-c)\mu(2B \cap \Omega)\\
        & > c\mu(2B \cap \Omega) \geq c\mu(B' \cap \Omega).
    \end{split}
\end{equation}
Therefore, from \eqref{A=8}, we get that \eqref{neg:conc:meas} holds. Lastly either \eqref{doublingcond} holds for \(B'\) or we do the same argument as in case 1 and pass to a smaller ball \(B_k'\) that satisfies \eqref{doublingcond}, \eqref{neg:conc:meas} and \eqref{meas:den:neg}. Either way we again get the contradiction to the existence of $E$ that satisfies \eqref{edef}.

Thus for every \(x \in \Omega\) \eqref{MDC} holds with our choice of \(\delta\).
To finish the proof of the lemma, let $x\in \overline{\Omega}$ and $r>0$. Choose $(y_n)\subset \Omega$ satisfying $d(x,y_n)<\frac{r}{2n}$. Then for \(n \geq 2\) we have $B(x,r-r/n) \subset B(y_n,r-{r}/{2n})\subset B(x,r)$ and hence, by the estimate already proved for centers in $\Omega$,
\begin{equation}
    \begin{split}
        \mu(B(x,r)\cap \Omega)&\geq \mu(B(y_n,r-{r}/{2n})\cap \Omega)\\
        & \geq \delta \mu(B(y_n,r-{r}/{2n}))\\
        & \geq \delta\mu(B(x,r-r/n)).
\end{split}
\end{equation}
Hence by passing to the limit we get that 
\begin{equation}
    \mu(B(x,r)\cap \Omega)\geq \delta \mu(B(x,r)).
\end{equation}
\end{proof}

The assumption of unboundedness is necessary, as the following example shows. Let \(p \in (1,\infty)\) and consider \(X = \{(x_1,x_2) \in \R^2 : -1 < x_2 < 0\} \cup B((0,2),1)\) with the distance induced by \(\R^2\) and measure \(\mu\) is the Lebesgue measure in \(\R^2\) restricted to \(X\). Consider \(\Omega = B((0,2),1)\). Now we can define \(E \colon M^{1,p}(\Omega) \to \dot{M}^{1,p}(X)\) as \[Eu \coloneqq \begin{cases}
    u &\text{on } \Omega,\\
    \barint_\Omega u\,d\mu &\text{otherwise.}
\end{cases}\] It is straightforward to show from the definition that \(g_{Eu} \coloneqq 2\big(g_u + \barint_{\Omega} g_u\,d\mu\big) \chi_\Omega\) is a Haj{\l}asz gradient for \(Eu\). 
Notice that for \(r  > 2\) and any \(x \in \Omega\) we have \(B(x,r) \cap \Omega = \Omega\). However \(\mu(\Omega) < \infty\) and \(\mu(B(x,r)) \to \infty\) as \(r \to \infty\). Thus for any \(\delta > 0\) there exists \(R > 2\) such that 
\[
\mu(B(x,R) \cap \Omega) < \delta \mu(B(x,R)).
\]

%%%%%%%%%%%%%%%

%%%%%%%%%%%%%%%%%%%%%%%%%%%%%%
\section{Proof of Theorem \ref{thm1}}\label{Lebext}

%\texttt{check the last item. Really $x\in\R^n$, or only $x\in U$?}
%%%%%%%%%%%%%%%%%%
\subsection{Proof of Theorem \ref{thm1}. First part.}
Let $\Omega$ be an $M^{1,p}$-extension domain. Let $E$ be a bounded $M^{1,p}$-extension operator. Let $\mathcal{B}= \{B(x_i,r_i)\}_{i\in I}$ be a Whitney covering of the open set
$U = X\setminus \overline\Omega$ as in Lemma \ref{Lemma 1} and let $
\{\phi_i\}_{i\in I}$ be the Lipschitz partition of unity as in Lemma \ref
{Lemma 2}.

Let
$$
J:=\{ i\in I :\ r_i\leq 1\}.
$$
For each $i\in J$, let $x_i^\star \in \Omega$ be as in Lemma \ref{Lemma 1} and define
$$
V:= \{x\in X: \dist(x,\Omega)\leq 8\}
$$
and for $x\in V\setminus\overline{\Omega}$ let
$$
I_x := \{ i\in I :\ x\in B(x_i,2r_i) \} \,.
$$
Then from Lemma \ref{Lemma 1}, the number of elements in $I_x$ is bounded
by $M$ and for each $i\in I_x$, since 
\begin{equation}
    B(x_i^\star,r_i)\subset B(x,5d(x,\Omega))
\end{equation}
by Proposition \ref{HKT}, we get that
\begin{equation}\label{eq32}
    \mu(B(x_i^\star,r_i)\cap \Omega) \sim \mu(B(x_i^\star, 5d(x,\Omega))\cap \Omega) \sim \mu(B(x,5d(x,\Omega)))
\end{equation}
Also, we claim that
$$
I_x \subset J \,.
$$ Indeed, if $i\in I\setminus J$, then $r_i> 1$ and hence for $z\in B(x_i,2r_i),
\dist(z,\Omega)\geq 8r_i> 8$, so $B(x_i,2r_i)\cap V=\emptyset$. Hence, $I_x
\subset J$, as claimed.
As a consequence,
\begin{equation}\label{POU}
    \sum_{i\in I_x}\phi_i(x)= \sum_{i\in I}\phi_i(x)=\sum_{i\in J}\phi_i(x)=1
\end{equation}

for $x\in V\setminus \overline{\Omega}$.

For $u\in M^{1,p}(\Omega)$, 
we define $ E_1$ by setting
\begin{equation}\label{def1a}
 E_1u(x):= \begin{cases}
 \sum_{i\in J}m_{u}(B(x_i^\star, r_i)\cap \Omega)\phi_{i}(x) &\ {\rm if}\
x\in X\setminus\overline{\Omega},\\
 u(x) &\ {\rm if}\ x\in \Omega.
 \end{cases}
\end{equation}
where $m_u(A)$ denotes the median value of $u$ on set $A \subset X$ defined by
\begin{equation*}
    m_u(A):= \max\{a\in \mathbb{R}, \mu(\{x\in A:u(x)<a\})\leq \mu(A)/2\}.
\end{equation*}

 Let $\delta= \min\{1/2,p/2\}$. Then by \cite[Lemma 2.2]{Zhou2015} we have that for each $c\in \R$,
\begin{equation}\label{delta}
    |m_{u}(B(x_i^\star,r_i)\cap \Omega)-c| \lesssim \big(\barint_{B(x_i^\star,r_i)\cap \Omega}|u(z)-c|^\delta d\mu(z)\big)^{1/\delta}. 
\end{equation}

%Let $\widetilde{\mathcal{B}}:= \{B_i\in \mathcal{B}: B_i\cap V \neq
%\emptyset\}$.

%{\rm Claim 1:} \(\lVert \tilde Eu\rVert_{L^p(X)} \leq C\lVert u\rVert_{L^p(\Omega)}\). Let \(x \in X \setminus \Omega\). Now  \begin{equation}\label{eq1.}
%\lvert \tilde E_1u (x)\rvert \leq \left\lvert \sum_{i \in J} (u)_{B_i^\star} \phi_i\right\rvert \leq \sum_{i \in I_x} \barint_{B_i^\star} \lvert u\rvert\, d\mu \leq C \barint_{B_x} \lvert u\rvert \,d\mu \leq CM u(x),
%\end{equation} thus the claim is obtained by Hardy-%Littlewood maximal theorem.

We first show that there exists $C>0$ and a non-negative measurable function $g_{\E}$ such that 
\begin{equation}
    |E_1u(x)-E_1u(y)|\leq Cd(x,y)(g_{\E}(x)+ g_{\E}(y))
\end{equation}
 holds for a.e $x,y \in V.$
%\(\lvert \tilde E_1u(x) - \tilde E_1u(y)\rvert \leq Cd(x,y)(M(g_u)(x) + M(g_u)(y))\) for almost every \(x,y \in V\) and thus \(\tilde E_1u \in M^{1,p}(V)\).

%\noindent
Case 1: Let \(x, y \in \Omega\). Then
\begin{equation}\label{maximal.}  
\begin{split}
    \lvert E_1u(x) -  E_1u(y) \rvert &= \lvert u(x) - u(y)\rvert \leq d(x,y)(g_u(x) + g_u(y)),
\end{split}
\end{equation}
and since $g_u(x)\leq \mathcal{M}g_u(x)$ whenever $x$ is a Lebesgue point of $g_u$, from \eqref{maximal.}, we get that for a.e. $x,y\in \Om$,
\begin{equation}
 \lvert E_1u(x) -  E_1u(y) \rvert\leq d(x,y)([\mathcal{M}g_u^\delta(x)]^{1/\delta} + [\mathcal{M}g_u^\delta(y)]^{1/\delta}).
\end{equation}
Case 2: Let \(x \in V \setminus \overline{\Omega}\), and $ y \in \Omega$, by $\sum_{i\in I_x}\phi_i(x)=1$, Lemma \ref{Lemma 2}, \eqref{delta}, \eqref{def1a} and \eqref{POU}, we obtain
\begin{equation}\label{eq24}
    \begin{split}
         \lvert  E_1u(x) - u(y)\rvert &\leq  \sum_{i \in I_x} \phi_i(x)|m_u(B(x_i^\star,r_i)\cap \Om) - u(y)|\\
          &\leq \sum_{i \in I_x} \phi_i(x)\big(\barint_{B(x_i^\star,r_i)\cap \Om}| u(z) - u(y)|^\delta d\mu(z)\big)^{1/\delta}\\
          &\lesssim \big(\barint_{B(x,5d(x,\Omega))\cap \Omega}|u(z)-u(y)|^\delta d\mu(z)\big)^{1/\delta}\\
           &\lesssim \big(\barint_{B(x,5d(x,\Omega))\cap \Omega}d(z,y)^\delta (g_{Eu}(z)+ g_{Eu}(y))^\delta d\mu(z)\big)^{1/\delta}
    \end{split}       
\end{equation}
For $y\in \Om$ and $z\in B(x,5d(x,\Om))\cap \Om$, since $d(x,y)\geq d(x,\Omega)$, we have $$d(z,y)\leq d(x,z)+ d(x,y)\leq 5d(x,\Omega)+ d(x,y) \lesssim d(x,y).$$ Hence from \eqref{eq24} and \eqref{eq32} we get that
\begin{equation}\label{Euv}
\begin{split}
    \lvert  E_1u(x) - u(y)\rvert &\lesssim d(x,y) \big(\barint_{B(x,5d(x,\Omega))}g_{Eu}(z)^\delta d\mu(z) +  \barint_{B(x,5d(x,\Omega))}g_{Eu}(y)^\delta d\mu(z) \big)^{1/\delta}\\
    & \lesssim d(x,y) \big(g_{Eu}(y)^{\delta}+ \mathcal{M}g_{Eu}^{\delta}(x)\big)^{1/\delta}\\
    & \lesssim d(x,y) \big( (\mathcal{M}g_{Eu}^\delta(y))^{1/\delta} + (\mathcal{M}g_{Eu}^{\delta}(x))^{1/\delta}\big)
 \end{split}   
\end{equation}

Case 3:
Let \(x,y \in V \setminus \overline \Omega\) such that \(d(x,y) \geq \min \{d(x,\Omega),d(y,\Omega)\}\). Without loss of generality, we can assume that \(d(x,\Omega) \leq d(y,\Omega)\). Observe that $\sum_{i\in I_x}\phi_i(x)= 1 = \sum_{i\in I_y}\phi_i(y)$.

From \eqref{def1a}, we have 
\begin{equation}\label{eq40}
    \lvert E_1u(x) - E_1u(y)\rvert = |\sum_{i\in I_x}\sum_{j\in I_y}\phi_i(x)\phi_j(y)(m_{u}(B(x_i^\star,r_i)\cap \Om)-m_{u}(B(x_j^\star,r_j)\cap \Om))|
\end{equation} 
Applying \cite[Lemma 2.2]{Zhou2015} twice, we get that
\begin{equation}\label{eq41}
    \begin{split}
        |m_{u}(B(x_i^\star,r_i)\cap \Om)-m_{u}(B(x_j^\star,r_j)\cap \Om)|&\lesssim \big( \barint_{B(x_i^\star,r_i)\cap \Om}\barint_{B(x_j^\star,r_j)\cap \Om}|u(z)-u(w)|^\delta d\mu(z) d\mu(w)\big)^{1/\delta}\\
        & \lesssim \big( \barint_{B(x,5d(x,\Om))\cap\Omega}\barint_{B(y, 5d(y,\Om))\cap \Omega}|u(z)-u(w)|^\delta d\mu(z) d\mu(w)\big)^{1/\delta}
    \end{split}
\end{equation}
 Hence combining Lemma \ref{Lemma 2}, \eqref{eq32}, \eqref{eq40} and \eqref{eq41}, we get that
\begin{equation}
\begin{split}
    \lvert E_1u(x) - E_1u(y)\rvert  &\lesssim \big( \barint_{B(x, 5d(x,\Om))\cap\Omega}\barint_{B(y, 5d(y,\Om))\cap \Omega}|u(z)-u(w)|^\delta d\mu(z) d\mu(w)\big)^{1/\delta}\\
    &\lesssim\big(\barint_{B(x,5d(x,\Omega))\cap \Omega}\barint_{B(y,5d(y,\Omega))\cap \Omega}d(z,w)^\delta (g_{Eu}(z)+ g_{Eu}(w))^\delta d\mu(z) d\mu(w)\big)^{1/\delta}
\end{split}    
\end{equation}
Observe that for each \(z \in B(x, 5d(x,\Om)) \cap \Omega\) and \(w \in B(y, 5d(y,\Om))\cap \Omega\), since $d(x,y) \geq \min\{d(x,\Omega), d(y,\Omega)\}$, we have $$ d(z,w)\leq d(x,y)+ 5d(x,\Om)+ 5d(y,\Om)\lesssim d(x,y).$$ The desired estimates follows from the similar calculations from Case 2.

\noindent Case 4:
Let \(x,y \in V \setminus \overline \Omega\) such that \(d(x,y) < \min \{d(x,\Omega),d(y,\Omega)\}\) and \(d(x,\Omega) \leq d(y,\Omega)\). Since \(\sum_{i \in I_x \cup I_y} (\phi_i(x) - \phi_i(y)) = 0\) we have
\begin{equation}\label{eq31}
\begin{split}
     \lvert E_1u (x) -  E_1u(y)\rvert &= | \sum_{i \in I_x \cup I_y}(\phi_i(x)- \phi_i(y))m_u(B(x_i^\star, r_i)\cap \Om)|\\
     & =  | \sum_{i \in I_x \cup I_y}(\phi_i(x)- \phi_i(y))(m_u(B(x_i^\star, r_i)\cap \Omega) - m_u({B(x,5d(x,\Om))\cap\Omega}))|
\end{split}     
\end{equation}
Combining Lemma \ref{Lemma 2} and \eqref{eq31} we get that
\begin{equation}\label{eq 45}
      \lvert  E_1u (x) - E_1u(y)\rvert \leq C \sum_{i \in I_x \cup I_y} \frac{d(x,y)}{r_i} |m_u(B(x_i^\star, r_i)\cap\Om)-m_u(B(x,5d(x,\Om))\cap\Omega)|
\end{equation}
Applying \cite[Lemma 2.2]{Zhou2015} and Proposition \ref{HKT}, we get that
\begin{equation}\label{eq 46}
    \begin{split}
        |m_u(B(x_i^\star, r_i)\cap \Om)&-m_u(B(x,5d(x,\Om))\cap\Omega)| \\
        &\lesssim \big(\barint_{B(x_i^\star, r_i)\cap\Om}\barint_{B(x,5d(x,\Om))\cap \Omega}|u(z)-u(w)|^\delta d\mu(w) d\mu(z)\big)^{1/\delta}\\
        & \lesssim \big(\barint_{B(x, 10d(x,\Om))\cap\Om}\barint_{B(x,10d(x,\Om))\cap \Omega}d(z,w)^\delta(g_{Eu}(z)+g_{Eu}(w))^\delta d\mu(w) d\mu(z)\big)^{1/\delta}
    \end{split}
\end{equation}
If $i\in I_x$ then from \eqref{eq32} we have $r_i\sim d(x,\Omega)$. Similarly if $i\in I_y$ then $r_i\sim d(y,\Omega)$. Next, since $d(x,\Om) \sim d(y,\Om)$ we get that for each $i\in I_x\cup I_y$, $r_i \sim d(x, \Omega)$.

Therefore, combining \eqref{eq 45}, \eqref{eq 46} and similar calculations from Case 2, we get
\begin{equation}
    \lvert  E_1u (x) - E_1u(y)\rvert \leq   Cd(x,y)(\mathcal{M}g_{Eu}^\delta(x))^{1/\delta}.
\end{equation}

Recall that $V:= \{x\in X: \dist(x,\Omega)\leq 8\}$. We define an \(L\)-Lipschitz cutoff function $\Phi$ by setting
\begin{equation}
    \Phi(x):= \max\{0, 1-\frac{1}{2}d(x,\Omega)\}.
\end{equation}
Now we define an extension operator 
\begin{equation*}
    E_2u:= \Phi E_1u
\end{equation*}

Then from \cite[Lemma 10]{HKTR} we get that \(E_2u\) is in \(M^{1,p}(X)\) with a Haj{\l}asz gradient defined as 
\begin{equation}\label{upgrad}
    g_{E_2u}:=(C[\mathcal{M}(g_{E_1u}^\delta)]^{1/\delta} + 1/2\lvert  E_1 u\rvert)\chi_{V}.
    \end{equation}

Towards the $L^p$-norm control,
let \(x \in V\) and define \(v\) as the zero extension of \(u\) to $X$. By using \eqref{def1a}, \eqref{delta} and Proposition \ref{HKT} we conclude that
\begin{equation}\label{eq 21}
\begin{split}
    \left\lvert E_1u(x)\right\rvert 
    &\leq \sum_{i\in I_x} \phi_{i}(x)|m_{u}(B(x_i^\star, r_i)\cap \Om)|\\
    &\lesssim \sum_{i\in I_x} \phi_i(x)\big( \barint_{B(x_i^\star, r_i)\cap \Om} |u(y)|^\delta d\mu(y)\big)^{1/\delta}\\
    &\lesssim \big(\barint_{B(x, 5d(x,\Om))} |v(y)|^\delta d\mu(y)\big)^{1/\delta}\\
    &\lesssim [\mathcal{M}(|v|^\delta)]^{1/\delta}(x)
    \end{split}
\end{equation}
Since $\Phi \equiv 0$ on $X \setminus V$, by using $L^{p/\delta}$-boundedness of $\mathcal{M}$, from \eqref{eq 21} we obtain 
\begin{equation}\label{eq 50}
    \int_{X}|E_2u(x)|^p d\mu(x) \lesssim \int_{\Om}|u(x)|^pd\mu(x).
\end{equation}
Since $E$ is a bounded $M^{1,p}$-extension operator, combining \eqref{upgrad} and $L^{p/\delta}$-boundedness of $\mathcal{M}$, we get that
\begin{equation}\label{eq34}
     \inf_{g_{E_2u}\in \mathcal D(E_2u)} \int_{X} g_{E_2u}(x)^pd \mu(x) \lesssim \int_{\Omega}|u(x)|^pd\mu(x) + \inf_{g_u\in \mathcal D_\Omega(u)} \int_{\Omega} |
g_u(x)|^pd\mu(x).
\end{equation}

From \cite[Lemma 9]{HKTR} we have $\mu(\partial \Om)=0$, hence by combining \eqref{eq34} and \eqref{eq 50} we get that
\begin{equation}\label{eq61}
\begin{split}
 \int_{X\setminus \Omega} | E_2u(x)|^pd\mu(x) + \inf_{g_{E_2u}\in \mathcal D(E_2u)}\int_{X
\setminus \Omega} &|g_{E_2u}(x)|^pd\mu(x)\\
& \leq \int_{X} | E_2u(x)|^pd\mu(x) + \inf_{g_{E_2u}\in \mathcal D(E_2u)}\int_{X} |g_{E_2u}(x)|^pd\mu(x)\\
&\lesssim \int_{\Omega}|u(x)|^pd\mu(x) + \inf_{g_u\in \mathcal D_\Omega(u)} \int_{\Omega} |
g_u(x)|^pd\mu(x).
\end{split}
\end{equation}

Towards the Lebesgue estimate, for finite $q>0$, we choose $\delta= \min\{1/2, q/2\}$ and denote $v$ as the zero extension of $u$ to $X$.
Since $\Phi \equiv 0$ on $X \setminus V$ and $\mu(\partial \Om)=0$, by using $L^{p/\delta}$-boundedness of $\mathcal{M}$, from \eqref{eq 21} we obtain 
\begin{equation}\label{eql}
    \int_{X}|E_2u(x)|^q d\mu(x) \lesssim \int_{\Om}|u(x)|^qd\mu(x).
\end{equation}    
Next, for $q=\infty$, combining \eqref{eq 21}, $\mu(\partial \Om)=0$ and $L^\infty$-boundedness of $\mathcal{M}$, we conclude that
\begin{equation}\label{filq}
    \|E_2 u\|_{L^\infty(X\setminus \Om)} \leq  \| u\|_{L^\infty( \Om)}.
\end{equation}
From \eqref{eq61} together
with \eqref{eql} and \eqref{filq}, we get that $E_2$ is a %linear
Lebesgue
$M^{1,p}$-extension operator.
\subsection{Proof of Theorem \ref{thm1}. Second part.}
Towards the second claim, let $\Omega$ be a bounded Lebesgue-Dirichlet $M^
{1,p}$-extension domain such that $0<\mu(\Omega)<\infty$. Let $E$
be a bounded $M^{1,p}$-extension operator such that
\begin{equation}\label{ideq1}  
 [Eu]_{\dot{M}^{1,p}(X)}\leq C [u]_{\dot{M}^{1,p}(\Om)}
\end{equation}
and
\begin{equation}\label{ideq}
 \|Eu\|_{L^{p}(X)}\leq C \|u\|_{L^p(\Om)}
 \end{equation}
for all $u\in M^{1,p}(\Omega)$.
Take $u(x)= \chi_{\Omega}(x)$. From \eqref{ideq1}, we have $[Eu]_{\dot{M}^{1,p}(X)}=0$, which implies that $Eu$ is a constant
function.
Since $Eu\in M^{1,p}(X)$, $Eu$ will be $\chi_{X}$, which contradicts \eqref{ideq}.
%%%%%%%%%%%%%%%%%%
\subsection{Proof of Theorem \ref{thm1}. Third part.}
Now assume that $\Omega$ is unbounded and let $E$ be a Lebesgue--
Dirichlet $M^{1,p}(\Omega)$-extension operator. Then $E$ is a  bounded
$M^{1,p}(\Omega)$-extension operator and there exists a $C>0$ such that
\begin{equation}\label{meq1}
  [Eu]_{\dot{M}^{1,p}(X)}\leq C [u]_{\dot{M}^{1,p}(\Om)}
 \end{equation}
 and
 \begin{equation}
 \| Eu\|_{L^p(X)}\leq C \|u\|_{L^p(\Omega)},
 \end{equation}  for all $u\in M^{1,p}(\Omega)$. Define $E_1=E$,
$$
 E_1: M^{1,p}(\Omega)\to \dot{M}^{1,p}(X) \,.
$$
 By using \eqref{meq1}, we get that
 \begin{equation}
 [E_1u]_{\dot{M}^{1,p}(X)}=[Eu]_{\dot{M}^{1,p}(X)} \leq C[u]_{\dot{M}^{1,p}(\Om)},
 \end{equation}
 which is the claimed bound.

Conversely, let $\Omega$ be unbounded and assume that there is an extension
operator
\begin{equation}
 E: M^{1,p}(\Omega) \to \dot{M}^{1,p}(X)
\end{equation}
satisfying, for some constant $C$,
 \begin{equation}\label{homext}
  [Eu]_{\dot{M}^{1,p}(X)}\leq C [u]_{\dot{M}^{1,p}(\Om)}
 \qquad\text{for all}\ u\in M^{1,p}(\Omega) \,.
 \end{equation}
Let $\mathcal{B}= \{B(x_i,r_i)\}_{i\in I}$ be a Whitney covering of the open set
$U = X\setminus \overline\Omega$ as in Lemma \ref{Lemma 1} and let $
\{\phi_i\}_{i\in I}$ be the Lipschitz partition of unity as in Lemma \ref
{Lemma 2}. For $x\in X\setminus\overline{\Omega}$, let $x_i^\star
$ be as in Lemma \ref{Lemma 1} and let
$$
I_x := \{ i\in I :\ x\in B(x_i,2r_i) \} \,.
$$
Then from Lemma \ref{Lemma 1}, the number of elements in $I_x$ is bounded
by $M$ and for each $i\in I_x$, since 
\begin{equation}
    B(x_i^\star,r_i)\subset B(x,5d(x,\Omega))
\end{equation}
by Lemma \ref{lem: lower measure bound}, we get that
\begin{equation}\label{eq32.}
    \mu(B(x_i^\star,r_i)\cap \Omega) \sim \mu(B(x_i^\star, 5d(x,\Omega))\cap \Omega) \sim \mu(B(x,5d(x,\Omega)))
\end{equation}

Let $u\in M^{1,p}(\Om)$ and $v$ be the zero extension of $u$. Define $E_1$ by setting
\begin{equation}\label{def2a}
 E_1u(x):= \begin{cases}
 \sum_{i\in I_x}m_{u}(B(x_i^\star, r_i)\cap \Omega)\phi_{i}(x) &\ {\rm if}\
x\in X\setminus\overline{\Omega},\\
 u(x) &\ {\rm if}\ x\in \Omega.
 \end{cases}
\end{equation}
where $m_u(A)$ denotes the median value of $u$ on set $A\subset X$ defined by
\begin{equation*}
    m_u(A):= \max\{a\in \mathbb{R}, \mu(\{x\in A:u(x)<a\})\leq \mu(A)/2\}.
\end{equation*}

 Let $\delta= \min\{1/2,p/2\}$. Then by \cite[Lemma 2.2]{Zhou2015} we have that for each $c\in \R$,
\begin{equation}\label{delta.}
    |m_{u}(B(x_i^\star,r_i)\cap \Omega)-c| \lesssim \big(\barint_{B(x_i^\star,r_i)\cap \Omega}|u(z)-c|^\delta d\mu(z)\big)^{1/\delta}. 
\end{equation}

Then $E_1u \in M^{1,p}(X),$ follow as in the proof of the first part using Lemma \ref{lem: lower measure bound} instead of Proposition \ref{HKT}. More precisely, there exists $C>0$ such that  
\begin{equation}\label{eq55}
    |E_1u(x)-E_1u(y)|\leq Cd(x,y)([\mathcal{M}g_{\E}^\delta(x)]^{1/\delta}+[\mathcal{M}g_{\E}^\delta(y)]^{1/\delta})
\end{equation}
 holds for a.e $x,y \in X.$

    Towards the $L^p$ norm control,  we get that $g_{\E}(x)= C [\mathcal{M}g_{\Eu}^\delta(x)]^{1/\delta}$ a.e on $X\setminus \Omega$. Hence
\begin{equation}\label{eq5.11.}
 \int_{X\setminus \overline{\Omega}}|g_{\E}(x)|^pd\mu(x) \leq 
\int_{X}|\mathcal{M}g_{\Eu}^\delta(x)|^{p/\delta} d\mu(x).
\end{equation}
By using $L^{p/\delta}(X)$ boundedness of $\mathcal{M}$ and \eqref{homext}, from \eqref{eq5.11.}, we get that
\begin{equation}\label{63}
 \inf_{g_u\in \mathcal D(E_1u)}\int_{X\setminus \overline{\Omega}}|g_{\E}(x)|^pd\mu(x) \lesssim
\inf_{g_u\in \mathcal D(E_1u)}\int_{X}|g_{\Eu}(x)|^pd\mu(x)\lesssim \inf_{g_u\in \mathcal D_\Omega(u)}\int_{\Omega}|g_u(x)|
^pd\mu(x). \end{equation}
Towards the $L^p$-norm control,
let \(x \in V\) and define \(v\) as the zero extension of \(u\) to $X$. By using \eqref{def2a}, \eqref{delta.} and Lemma \ref{lem: lower measure bound} we conclude that
\begin{equation}\label{eq 21.}
\begin{split}
    \left\lvert E_1u(x)\right\rvert 
    &\leq \sum_{i\in I_x} \phi_{i}(x)|m_{u}(B(x_i^\star, r_i)\cap \Om)|\\
    &\lesssim \sum_{i\in I_x} \phi_i(x)\big( \barint_{B(x_i^\star, r_i)\cap \Om} |u(y)|^\delta d\mu(y)\big)^{1/\delta}\\
    &\lesssim \big(\barint_{B(x, 5d(x,\Om))} |v(y)|^\delta d\mu(y)\big)^{1/\delta}\\
    &\lesssim [\mathcal{M}(|v|^\delta)]^{1/\delta}(x)
    \end{split}
\end{equation}
By integrating over $X\setminus \overline{\Om}$, we conclude that
\begin{equation}\label{maxi1}
\int_{X\setminus \overline{\Omega}} |E_1 u(x)|^pd\mu(x)
\lesssim\int_{X}|M(|v|^\delta)(x)|^{p/\delta}d\mu(x).
\end{equation}
Since the maximal operator is bounded on $L^{p/\delta}(X)$, from \eqref{maxi1} we get that
\begin{equation}\label{max.}
    \int_{X\setminus \overline{\Omega}} |E_1 u(x)|^pd\mu(x)
\lesssim\int_{\Omega}|u(x)|^{p}d\mu(x).
\end{equation}

Since $\mu(\partial\Omega)=0$, we conclude from \eqref{63} and \eqref{max.} that
\begin{equation}\label{61}
 \int_{X\setminus \Omega} | E_1u(x)|^pd\mu(x) + \inf_{g_u\in \mathcal D(E_1u)}\int_{X
\setminus \Omega} |g_{\E}(x)|^pd\mu(x)
\lesssim \int_{\Omega}|u(x)|^pd\mu(x) + \inf_{g_u\in \mathcal D_\Omega(u)}\int_{\Omega} |
g_u(x)|^pd\mu(x).
\end{equation}

Towards the Lebesgue estimate, for finite $q>0$, we choose $\delta= \min\{1/2, q/2\}$ and denote $v$ as the zero extension of $u$ to $X$. By using similar computations as in \eqref{eq 21.} we get that
\begin{equation}\label{eqlq}
        \left\lvert E_1u(x)\right\rvert \lesssim [\mathcal{M}(|v|^\delta)]^{1/\delta}(x).
\end{equation}
By taking integration over $X\setminus \overline{\Om}$, we conclude that
\begin{equation}\label{Lq}
\int_{X\setminus \overline{\Omega}} |E_1 u(x)|^qd\mu(x)
\lesssim\int_{X}|M(|v|^\delta)(x)|^{q/\delta}d\mu(x).
\end{equation}
Since the maximal operator is bounded on $L^{q/\delta}(X)$ and $\mu(\partial\Om)=0$, from \eqref{Lq} we get that
\begin{equation}\label{maxlq}
    \int_{X\setminus {\Omega}} |E_1 u(x)|^qd\mu(x)
\lesssim\int_{\Omega}|u(x)|^{q}d\mu(x).
\end{equation}
Next, for $q=\infty$, combining \eqref{eqlq}, $\mu(\partial \Om)=0$ and $L^\infty$-boundedness of $\mathcal{M}$, we conclude that
\begin{equation}\label{maxlqq}
    \|E_1 u\|_{L^\infty(X\setminus \Om)} \leq  \|E_1 u\|_{L^\infty( \Om)}.
\end{equation}
Combining \eqref{max.}, \eqref{61}, \eqref{maxlqq} and \eqref{maxlq}  we conclude that $E_1$ is a %linear
Lebesgue-Dirichlet $M^{1,p}$-extension operator.
%%%%%%%%%%%%%%%%%%%%%%%
\section{Proof of Theorem \ref{thm2}}\label{dicleb}
\begin{proof}
Let $0<p<\infty$ and let $\Omega\subset X$ be a bounded $M^{1,p}$-
extension domain and fix a ball $B\subset X$ such that $\Omega \subset B$.

Let $\mathcal{W}_1$ be a Whitney covering of $X\setminus
\overline{\Omega}$ and $\{\phi_i\}_{i\in I}$ be the associated Lipschitz
partition of unity as in Lemmas \ref{Lemma 1} and \ref{Lemma 2}.

Define
\begin{equation*}
 \mathcal{W}_2:= \{B(x_i,r_i)\in \mathcal{W}_1 \hspace{2mm} \text{such
that}\hspace{2mm} B(x_i,2r_i)\cap B\neq \emptyset\},
\end{equation*}

and $$I_{B}:= \{i\in I : B(x_i,r_i) \in \mathcal{W}_2\}.$$

For each $i\in I_B$, define
\begin{equation}
 B_i^\star:= B(x_i^\star, r_i)\cap \Omega.
\end{equation}
Since $\Omega$ is a bounded $M^{1, p}$-extension domain, for every $u\in
M^{1, p}(\Omega)$, there exists a function $E_1u\in M^{1, p}(B)$ such
that $E_1u\big|_{\Omega}\equiv u$ and
\begin{equation} \label{eq:extension1}
 \|E_1u\|_{M^{1, p}(B)}\leq C\|u\|_{M^{1,p}(\Omega)},
\end{equation}
where $C>0.$\\
 Define
\begin{equation}
 E_2u:= E_1(u-m_u(\Omega))+m_u(\Omega).
\end{equation}
where $m_u(\Omega)$ denotes the median of $\Omega$.

For every $\gamma \in \R$, we have
\begin{equation}
    |m_u(\Om)-\gamma|\leq \big(\frac{2}{\mu(\Om)}\int_{\Om}|u(z)-\gamma|^pd\mu(z)\big)^{1/p}.
\end{equation}
By using triangle inequality, from  \eqref{global p Poincare} we also get that
\begin{equation}\label{homeq}
    \|u-m_u(\Om)\|_{L^p(\Om)} \lesssim \inf_{\gamma\in \R}\|u-\gamma\|_{L^p(\Om)}\lesssim \diam(\Om)[u]_{\dot{M}^{1,p}(\Om)}
\end{equation}
Combining \eqref{eq:extension1} and \eqref{homeq}, we conclude that 
\begin{equation}\label{eq:extension2} 
[E_2u]_{\dot{M}^{1,p}(B)}= [E_1(u-m_u(\Om))]_{\dot{M}^{1,p}(B)}\lesssim [u]_{\dot{M}^{1,p}(\Om)}, 
\end{equation}

Define $a_i$ for each $B(x_i,r_i)\in \mathcal{W}_2$ by setting
\begin{equation}
 a_i:= \begin{cases}
 m_u({B_i^\star}), &\ {\rm if}\ r_i\leq 1,\\
 m_u(\Omega), &\ {\rm if}\ r_i>1.
 \end{cases}
\end{equation}
Define $E_3$ by setting
\begin{equation}\label{def}
E_3u(x):= \begin{cases}
 \sum_{i\in I_B}a_i\phi_{i}(x), &\ {\rm if}\ x\in B\setminus\overline
{\Omega},\\
 u(x),&\ {\rm if}\ x\in \Omega.
\end{cases}
\end{equation}

Let $B_i= B(x_i,r_i)\in \mathcal{W}_2$. If $r_i$ and the radius of each neighboring cube of $B(x_i,r_i)$ are less than 1, the desired estimates follow as in the proof of the third part of Theorem\ref{thm1}, using \eqref{eq:extension2} instead of \eqref{homext} and Proposition \ref{HKT} instead of Lemma \ref{lem: lower measure bound}. Notice that there are only finitely many
$B_i$ with $r_i>1$ in $\mathcal{W}_2$.

If for some $B_i\in \mathcal{W}_2$ the radius $r_i>1$ and all of its neighboring balls have radius greater than $1$, then each corresponding coefficient equals $m_u(\Omega)$. Therefore, $E_3u(x) = m_u(\Omega)\sum_i\phi_i(x) = m_u(\Omega),$ and consequently it does not contribute to Haj{\l}asz gradient norm.

Next, let $B_0=B(x_0,r_0)\in \mathcal{W}_2$ be such that $r_0<1$. Suppose that for some $i\in I$ there is a neighbor $B_i=B(x_i,r_i)$ of $B_0$ such that $r_i>1$. 
For $i$, from \eqref{delta} and Jensen's inequality, we get that
\begin{equation}\label{eq77}
\begin{split}
    |a_{i}-a_0| =|m_u(\Om)-m_u({B_0^\star})|&\lesssim \big(\barint_{\Omega}\barint_{B_0^\star}|u(x)-u(y)|^\delta d\mu(x)d\mu(y)\big)^{1/\delta}\\
    & \lesssim \big(\barint_{\Omega}\barint_{B_0^\star}d(x,y)^\delta(g_{Eu}(x)+ g_{Eu}(y))^\delta d\mu(x)d\mu(y)\big)^{1/\delta}\\
    &\lesssim \diam(\Om)\big(\barint_{\Omega}\barint_{B_0^\star}(g_{Eu}(x)+ g_{Eu}(y))^\delta  d\mu(x)d\mu(y)\big)^{1/\delta}
    \end{split}
 \end{equation}

Since $\Omega$ is bounded and $r_i>1$, there exists $C$ such that $ \diam(\Omega) \lesssim r_i $.
Hence from \eqref{eq77} and Proposition \ref{HKT}, we get that
\begin{equation}\label{eq80}
\begin{split}
    |a_{i}-a_0|&\lesssim r_i\big(\mathcal{M}g_{Eu}^\delta(x_0)\big)^{1/\delta}
\end{split}
 \end{equation}
Combining \eqref{eq80} and the estimates from the proof of the third part of Theorem
\ref{thm1}, using
\eqref{eq:extension2} instead of \eqref{homext} and Proposition \ref{HKT}
instead of Lemma \ref{lem: lower measure bound},  we conclude the proof.

\end{proof}
\begin{remark}
    In the proof of Theorem \ref{thm1} and Theorem \ref{thm2}, we cannot get the linearity, as medians are non linear in general. However, linearity can be obtained when we restrict ourselves in $p,q \geq 1$ by using an average value instead of medians. This follows from a slight modification of the proof of \cite[Theorem 5]{HKTR}.
\end{remark}
%%%%%%%%%%%%%%%%%%%%%%
%%%%%%%%%%%%%%%%%%%%%%

\section*{Declarations}

\subsection*{Data Availability Statements}This manuscript has no associated data.

\subsection*{Conflict of Interests}
The authors have no conflict of interest to declare.

\subsection*{AI usage}
We used ChatGPT to review the manuscript and to suggest enhancements to the introduction and the abstract.
%%%%%%%%%%%%%%%%%%
\bibliographystyle{alpha}
\bibliography{bibliography}
% \begin{thebibliography}{29}
% \bibitem{KMZ}
% P. Koskela, R. Mishra and Z. Zhu, Sobolev Versus Homogeneous Sobolev Extension.
% https://arxiv.org/abs/2411.11470.
% \bibitem{HKT}
% Haj{\l}asz, Piotr and Koskela, Pekka and Tuominen, Heli
% \textit{Sobolev embeddings, extensions and measure density condition} J.Funct. Anal. 254 (2008), no. 5, 1217b1234.

% \bibitem{HK}
% Heinonen, Juha and Koskela, Pekka, %\textit{Quasiconformal maps in metric spaces with controlled geometry}, Acta Math.
% \end{thebibliography}
\end{document}